\documentclass[11pt]{amsart}
\usepackage[margin=1in]{geometry}
\usepackage[utf8x]{inputenc}
\usepackage[OT4]{fontenc}
\usepackage[T1]{fontenc}
\usepackage{amssymb,amsfonts,amsmath,bbm,mathrsfs,stmaryrd}
\usepackage{xcolor}
\usepackage{url}
\usepackage{relsize}
\usepackage{enumerate}
\usepackage{tikz-cd}

\usepackage[colorlinks,
             linkcolor=black!75!red,
             citecolor=blue,
             pdftitle={},
             pdfauthor={x},
             pdfproducer={pdfLaTeX},
             pdfpagemode=FullScreen,
             bookmarksopen=true,
             bookmarksnumbered=true]{hyperref}

\usepackage{tikz}
\usetikzlibrary{arrows,calc,decorations.pathreplacing,decorations.markings,intersections,shapes.geometric,through,fit,shapes.symbols,positioning,decorations.pathmorphing}

\usepackage{cleveref}
\usepackage{comment}

\creflabelformat{enumi}{label*=\arabi$C^*$}

\crefname{section}{Section}{Sections}
\crefformat{section}{#2Section~#1#3}
\Crefformat{section}{#2Section~#1#3}

\crefname{subsection}{\S}{\S\S}
\crefformat{subsection}{#2\S#1#3}
\Crefformat{subsection}{#2\S#1#3}

\theoremstyle{plain}

\makeatletter
\def\@endtheorem{\endtrivlist\@endpetrue}
\makeatother

\newtheorem{lemma}{Lemma}[section]
\newtheorem{proposition}[lemma]{Proposition}
\newtheorem{corollary}[lemma]{Corollary}
\newtheorem{theorem}[lemma]{Theorem}

\theoremstyle{definition}

\newtheorem{definition}[lemma]{Definition}
\newtheorem{example}[lemma]{Example}
\newtheorem{remark}[lemma]{Remark}

\def\polhk#1{\setbox0=\hbox{#1}{\ooalign{\hidewidth
    \lower1.5ex\hbox{`}\hidewidth\crcr\unhbox0}}}

\newcommand{\bes}{\begin{equation*}}
\newcommand{\ees}{\end{equation*}}
\newcommand{\be}{\begin{equation}}
\newcommand{\ee}{\end{equation}}

\allowdisplaybreaks

\usetikzlibrary{cd}

\begin{document}

\title{Coequalizers of graph algebras}

\author{Jack Spielberg}
\address{School of Mathematical and Statistical Sciences,
Arizona State University, 901 S Palm Walk, Tempe, AZ 85281, U.S.A.}
\email{spielberg@asu.edu}

\author{Antoni \'Smidoda}
\address{Instytut Matematyczny, Uniwersytet Wroc\l{}awski,
pl. Grunwaldzki 2/4, 50-384 Poland}
\email{antoni.smidoda@phd.uwr.edu.pl}

\author{Mariusz Tobolski}
\address{Instytut Matematyczny, Uniwersytet Wroc\l{}awski,
pl. Grunwaldzki 2/4, 50-384 Poland}
\email{mariusz.tobolski@math.uni.wroc.pl}

\date{}

\begin{abstract}
Admissible pushouts of directed graphs can contravariantly induce pullbacks of graph algebras. Here we consider the 
corresponding question for equalizers and coequalizers. First, we prove that equalizers
exist in the admissible categories of graphs and relative graphs. Then we establish contravariant functoriality for 
relative Cohn path algebras and relative graph $C^*$-algebras and show that the resulting
functors turn equalizers into graded and gauge-equivariant coequalizers, respectively. The same conclusion holds for 
Leavitt path algebras and graph $C^*$-algebras. We also show that the quotient maps arising as such coequalizers in the 
graph case are precisely those whose kernels are generated by vertex projections. As an application, we realize the 
canonical quotients imposing additional Cuntz--Krieger relations as coequalizers induced by inclusions of graphs. In 
particular, the coequalizer of the two coordinate projections in the Toeplitz pullback presentation of the generic 
Podle\'s sphere is the circle algebra together with the Toeplitz symbol map.
\end{abstract}

\maketitle

\section{Introduction}

Path algebras provide a link between directed graphs and the representation theory of associative algebras
(see~\cite{ASS}). Their bases are indexed by finite paths and multiplication is induced by their concatenation. 
The role of directed graphs (or quivers) in representation theory goes back to
Gabriel~\cite{Gabriel}. On the analytic side, graph $C^*$-algebras generalize the algebras introduced
by Cuntz~\cite{Cuntz77} and by Cuntz and Krieger~\cite{cuntzkrieger}. Kumjian, Pask, Raeburn, and Renault~\cite{KPRR}
studied these algebras using groupoids associated to locally finite directed graphs. Bates, Pask, Raeburn,
and Szyma\'nski~\cite{BPRS} developed the theory for row-finite graphs, and Fowler, Laca, and Raeburn~\cite{FLR}
treated graphs with infinite emitters. Adjoining a reverse edge for each edge and imposing the
Cuntz--Krieger relations on the resulting path algebra gives the Leavitt path algebra (see~\cite{AASM}). This 
construction generalizes the algebras introduced by Leavitt~\cite{Leavitt} and was developed independently by Abrams 
and Aranda Pino~\cite{AP05} and by Ara, Moreno, and Pardo~\cite{AMP}. Over the complex numbers, the graph $C^*$-algebra 
is the universal enveloping $C^*$-algebra of the Leavitt path algebra. 
In the relative versions of these constructions, the additional relations are imposed only at a prescribed subset of 
the regular vertices (see~\cite{AASM,MT}).

There is a natural question of functoriality of the aforementioned constructions. An early instance of the 
contravariant functoriality of graph $C^*$-algebras appears in~\cite{KPRR}, where passing to the subgraph on the 
complement of a saturated hereditary set of vertices realizes a quotient of the graph $C^*$-algebra. Although this 
subgraph is commonly called a quotient
graph~(see~\cite{AASM}), it is the algebra that is quotiented. We therefore follow 
Katsura~\cite{katsura3} in describing the subgraph in terms of the invariant set of vertices on which the
graph is restricted. Katsura~\cite{katsura2} further established contravariant functoriality
for topological graph $C^*$-algebras using regular factor maps. In the setting of directed graphs, Hajac and the third 
author~\cite{HT} independently recovered the corresponding conditions for ordinary graph homomorphisms
and used them to introduce the admissible category of graphs. They established contravariant functoriality on this 
category for both Leavitt path algebras and graph $C^*$-algebras.
In this paper, we extend these two functoriality results to relative graphs, namely, we introduce admissible 
homomorphisms of relative graphs and show that they induce homomorphisms in the opposite direction between the 
corresponding relative Cohn path algebras and between the corresponding relative graph $C^*$-algebras.

The main motivation for finding the conditions ensuring the contravariant functoriality in~\cite{HT} were 
the pushout-to-pullback theorems for graph algebras, which we now recall. 
The $C^*$-algebras of even-dimensional quantum spheres studied by Hong and Szyma\'nski~\cite{HS} provide 
examples in which a union of directed graphs induces a pullback of 
the associated $C^*$-algebras. Hajac, Reznikoff, and the third author~\cite{HRT} gave conditions under which a 
decomposition of a graph into two subgraphs gives rise to such a~pullback. 
Brooker and the first author~\cite{BS} extended the gluing 
problem to relative graphs and obtained necessary and sufficient conditions for the corresponding pullback
property. Hajac and the third author~\cite{HT} proved pushout-to-pullback theorems for Leavitt path algebras and graph
$C^*$-algebras beyond the case of unions of graphs. Related pullback results were obtained by Robertson and Szyma\'nski
for $C^*$-algebras of correspondences~\cite{RS}, and by Gothe, Quigg, and the third author for $C^*$-algebras of topological 
graphs~\cite{GQT}. Additionally, Frei~\cite{Frei} described the imposition of covariance relations in 
relative Cuntz--Pimsner algebras by means of coequalizers. 

In the present paper, we ask when a coequalizer of homomorphisms induced by graph maps can be obtained from an
equalizer of the graph maps themselves, in parallel with the pushout-to-pullback results discussed above. In the usual 
quotient problem, one starts with an ideal or with graph data specifying the ideal and asks how to realize
the quotient as a graph algebra. Here we start with two admissible graph homomorphisms with 
common domain and codomain. The coequalizer of the induced algebra homomorphisms is the quotient by the ideal 
generated by their differences. Can one determine a~graph presentation of this quotient directly from
the original pair of graph homomorphisms? We show that the ideal generated by the differences of the induced 
homomorphisms is generated by vertices alone, and determine these vertices directly from the original graph maps. 
Therefore, the coequalizer problem reduces to an explicit construction using invariant subsets, followed by the 
passage from relative graphs to ordinary graphs. In contrast to pushouts, we are able to prove that equalizers always 
exist in the admissible categories of graphs and relative graphs. Then we show that they provide
such presentations and that the induced algebra homomorphisms are the corresponding quotient maps. 
The first difficulty is that the equalizer in the category of directed graphs need not
be an equalizer in the admissible category as its inclusion may fail to be admissible.
Even if the inclusion is admissible, the factorization of an admissible homomorphism
through the ordinary equalizer need not be regular. We therefore construct equalizers
first in the admissible category of relative graphs. Furthermore, we prove that the standard construction associating an ordinary graph to a relative graph is right adjoint to the embedding of the admissible category of graphs into the admissible category of relative graphs. It therefore preserves equalizers and yields their existence in the ordinary admissible category. When the ordinary graph equalizer has an admissible inclusion, we prove that it is an equalizer in the admissible category precisely when there are no breaking vertices relative to it. 
Our main result is that the relative Cohn path algebra functor transforms equalizers of
admissible relative graph homomorphisms into coequalizers of the induced graded algebra homomorphisms.
As a corollary, we obtain the same result for Leavitt path algebras, and the passage to enveloping $C^*$-algebras 
yields the corresponding results for ordinary and relative graph $C^*$-algebras. Conversely, we show that every 
quotient of a Leavitt path algebra or a graph $C^*$-algebra by an ideal generated by vertex idempotents or vertex 
projections, respectively, can be realized as a coequalizer of two homomorphisms induced by admissible graph 
inclusions. As an application, we realize the canonical quotient that imposes additional Cuntz--Krieger relations as 
the coequalizer of two homomorphisms induced by inclusions of graphs. We illustrate this construction with the generic 
Podle\'s sphere, where the two coordinate projections from its realization as a pullback of two Toeplitz algebras have 
the circle algebra together with the Toeplitz symbol as their coequalizer.

Section~2 contains the preliminaries. In Section~3, we prove contravariant functoriality
for relative graph algebras and establish the adjunction. In Section~4, we construct the
equalizers, prove the coequalizer theorems, and apply them to quotients of graph algebras. Throughout, algebras are 
associative, need not be unital, and the zero algebra is allowed. Homomorphisms of $k$-algebras are $k$-linear and 
neither algebra homomorphisms nor $*$-homomorphisms are required to preserve units. Graded homomorphisms preserve 
degree, and actions on $C^*$-algebras are (strongly) continuous in the point-norm topology. Ideals are two-sided, and ideals of $C^*$-algebras are norm closed unless otherwise specified.

\subsection*{Acknowledgements} The authors are grateful to Anna Wysoczańska-Kula for useful suggestions on the 
preliminary version of the paper. This work is part of the project “Applications of graph algebras and higher-rank 
graph algebras in noncommutative geometry” partially supported by NCN grant UMO-2021/41/B/ST1/03387.

\subsection*{AI statement} The research direction, constructions, theorems, and original mathematical ideas 
are the authors' own. The authors used ChatGPT (Sol and Astra) as an auxiliary tool during the preparation of this 
manuscript, primarily for identifying relevant literature, checking technical arguments and calculations, and 
improving the exposition.

\section{Preliminaries}

\subsection{Graphs}

A (directed) \textit{graph} $E$ is defined as a quadruple $(E^0, E^1, s_E, r_E)$, where $E^0$ is the set of vertices, 
$E^1$ is the set of edges, and $s_E, r_E: E^1 \rightarrow E^0$ are the source and range maps, respectively. A vertex 
$v \in E^0$ is
\begin{itemize}
    \item \emph{regular} if $0 < |s^{-1}(v)| < \infty,$
    \item a~{\em sink} if $|s^{-1}(v)| = 0,$
    \item an~\emph{infinite emitter} if $|s^{-1}(v)| = \infty,$
    \item {\em singular} if it is not regular (i.e. a sink or an infinite emitter).
\end{itemize}
In what follows, $\operatorname{reg}(E)$ denotes the set of regular vertices of $E$.

A~\emph{finite path} in a graph $E$ is a finite sequence of edges $e_1\dots e_n$ such that $r(e_i) = s(e_{i+1})$ for 
each $i = 1, \dots, n-1$. We write $|\alpha|$ for the {\em length of a path} $\alpha$, which is the number of its 
edges. Every vertex is a path of length zero. The set of all finite paths is denoted by $\operatorname{Path}(E)$. The 
source and range maps can be naturally extended to $\operatorname{Path}(E)$.

\subsection{Relative graphs}

A \emph{relative graph} is a pair $(E,R)$, where $E$ is a graph and $R\subseteq \operatorname{reg}(E)$.
Given a relative graph $(E,R)$, we consider the set
\[
V:=\operatorname{reg}(E)\setminus R.
\]
Following~\cite[Definition~1.5.16]{AASM}, we associate to $(E,R)$ the graph $E_R$ with the vertex set
\[
E_R^0:=E^0\sqcup\{v':v\in V\}
\]
and the edge set
\[
E_R^1:=E^1\sqcup\{e':e\in E^1,\ r_E(e)\in V\}.
\] 
Here the primed vertices and edges are distinct copies of the corresponding original (unprimed) vertices and edges. 
The source and range maps are defined by
\[
s_{E_R}(e):=s_E(e),\qquad
r_{E_R}(e):=r_E(e),
\qquad e\in E^1,
\]
\[
s_{E_R}(e'):=s_E(e),\qquad
r_{E_R}(e'):=r_E(e)',
\qquad e\in E^1,\ r_E(e)\in V.
\]
Note that every primed vertex is a sink.

\subsection{Invariant subsets and breaking vertices}\label{invariantsub}

Let $E$ be a graph. We recall the notion of an invariant subset introduced by Katsura~\cite{katsura3}, using our
source-range convention. A subset $X^0\subseteq E^0$ is \emph{positively invariant} if
\[
r_E(e)\in X^0\implies s_E(e)\in X^0
\qquad\text{for every }e\in E^1,
\]
and \emph{negatively invariant} if every vertex $v\in X^0\cap \operatorname{reg}(E)$ emits an edge whose
range belongs to $X^0$. We call $X^0$ \emph{invariant} if it is both positively and negatively invariant.

\begin{remark}
    Invariant subsets are in one-to-one correspondence with hereditary saturated subsets (see, e.g.~\cite{AASM}). In fact, $X^0\subseteq E^0$ is positively invariant if and only if $E^0\setminus X^0$ is hereditary and negatively invariant if and only if its complement is saturated.
\end{remark}

Given a positively invariant subset $X^0\subseteq E^0$, we define a subgraph $X$ with the vertex set $X^0$,
the edge set $X^1:=r_E^{-1}(X^0)$, and the source and range maps $s_X:=s_E|_{X^1}$ and $r_X:=r_E|_{X^1}$.
The positive invariance of $X^0$ ensures that the source and range maps are well defined. Finally, we define
the set of \emph{breaking vertices} relative to the subgraph $X$ by
\begin{equation}\label{breaking}
B_X:=
\left\{
v\in X^0~:~
|s_E^{-1}(v)|=\infty,\quad
0<|s_X^{-1}(v)|<\infty
\right\}.
\end{equation}

\subsection{Admissible categories of graphs and relative graphs} 
A {\em graph homomorphism} $\varphi:E\to F$ between graphs $E$ and $F$ is a pair  $(\varphi^0,\varphi^1)$ 
consisting of maps 
\[
\varphi^0:E^0\longrightarrow F^0\qquad\text{and}\qquad \varphi^1:E^1\longrightarrow F^1
\]
such that $\varphi^0\circ s_E=s_F\circ\varphi^1$ and $\varphi^0\circ r_E=r_F\circ\varphi^1$. Following~\cite{HT}, we say that a graph homomorphism $\varphi:E\to F$ is
 \begin{itemize}
        \item \emph{proper} if $|(\varphi^0)^{-1}(v)| < \infty$ for every $v \in F^0$ and $|(\varphi^1)^{-1}(e)| < \infty$ for every $e \in F^1$, 
        \item \emph{target bijective} if, for every $e \in F^1$, the map
        \[
        (\varphi^1)^{-1}(e) \ni x \longmapsto r_E(x) \in (\varphi^0)^{-1}(r_F(e))
        \]
        is bijective. 
        \item \emph{regular} if $(\varphi^0)^{-1}(\text{reg}(F)) \subseteq \text{reg}(E)$, 
        \item \emph{admissible} if it is proper, target bijective, and regular.
    \end{itemize}
    Directed graphs and admissible graph homomorphisms form a category (see~\cite{HT}), which we call the {\em admissible category of graphs}. The notion of an admissible graph homomorphism should be compared with the definition of a regular factor map between topological graphs~\cite{katsura2}.

    Let us turn to relative graphs. We say that $\varphi: (E, A) \rightarrow (F, B)$ is an {\em admissible relative graph homomorphism} if
    \begin{itemize}
        \item $\varphi$ is a proper target-bijective graph homomorphism from $E$ to $F$,
        \item $(\varphi^0)^{-1}(B) \subseteq A$.
    \end{itemize}
    The case of admissible injective relative graph homomorphisms was considered in~\cite{BS}. From the above discussion of the admissible category of graphs and the properties of the preimage, the relative graphs together with admissible relative graph homomorphisms form a category, which we call the {\em admissible category of relative graphs}.

\subsection{Graph algebras} Let $E$ be a graph. The \emph{path algebra} is defined as follows. We set
\[
kE:=\{f:\operatorname{Path}(E)\to k:\operatorname{supp}(f)\text{ is finite}\},
\]
where $k$ is a field. It has a basis $\{\chi_p:p\in \operatorname{Path}(E)\}$, with $\chi_p(q)=\delta_{p,q}$ (the Kronecker symbol), and an associative multiplication defined by the bilinear extension of the formulas
\[
\chi_p\chi_q=
\begin{cases}
\chi_{pq},&r_E(p)=s_E(q),\\
0,&\text{otherwise}.
\end{cases}
\]
In particular, $k\emptyset=\{0\}$.

The \emph{extended graph} $\bar E$ is obtained from $E$ by adjoining a {\em ghost} edge $e^*$ for each $e\in E^1$. Thus
\[
\bar E^0=E^0,\qquad
\bar E^1=E^1\sqcup\{e^*:e\in E^1\},
\]
with the original source and target maps on $E^1$ and
\[
s_{\bar E}(e^*)=r_E(e),\qquad
r_{\bar E}(e^*)=s_E(e).
\]
For $p=e_1\cdots e_n$, put $p^*=e_n^*\cdots e_1^*$, and set $v^*=v$ for $v\in E^0$.

\begin{definition}\label{relativecohn}
Let $E$ be a graph, $k$ a field, and $R\subseteq \operatorname{reg}(E)$. The \emph{relative Cohn path algebra} $C_k^R(E)$ is the quotient of $k\bar E$ by the ideal generated by the relations
\begin{enumerate}
    \item[{\rm (CK1)}] $\chi_{e^*}\chi_f-\delta_{e,f}\chi_{r_E(e)}$ for all
 $e,f\in E^1,$
    \item[{\rm (CK2)}] $\sum_{e\in s_E^{-1}(v)}\chi_e\chi_{e^*}-\chi_v$ for all $v\in R.$
\end{enumerate}
The algebras
\[
C_k(E):=C_k^\emptyset(E),
\qquad
L_k(E):=C_k^{\operatorname{reg}(E)}(E)
\]
are called the \emph{Cohn path algebra} and the \emph{Leavitt path algebra}, respectively.
\end{definition}
The following theorem identifies the relative Cohn path algebra of $(E,R)$ with the Leavitt path algebra of the
associated graph $E_R$ (see~\cite[Theorem~1.5.18]{AASM}).
\begin{theorem}\label{cohnleavitt}
Let $(E,R)$ be a relative graph and let $k$ be a field.
Then
\[
C_k^R(E)\cong L_k(E_R)
\]
as $k$-algebras.
\end{theorem}

The relations (CK1) and (CK2) are often called the {\em Cuntz--Krieger relations}~(see~\cite{cuntzkrieger}). For 
$k=\mathbb C$, the assignments
\[
[\chi_v]^*=[\chi_v],\qquad
[\chi_e]^*=[\chi_{e^*}],\qquad
[\chi_{e^*}]^*=[\chi_e]
\]
extend to an antilinear involution, making $C_{\mathbb C}^R(E)$ a complex $*$-algebra for every 
$R\subseteq\operatorname{reg}(E)$. In particular, this gives the involution on $L_{\mathbb C}(E)$.
\begin{definition}
Let $(E,R)$ be a relative graph. The \emph{relative graph $C^*$-algebra} $C^*(E,R)$ is the universal enveloping
$C^*$-algebra of $C_{\mathbb C}^R(E)$, equipped with the involution that fixes the vertices and interchanges the edges
and their ghost edges. The algebras
\[
\mathcal T(E):=C^*(E,\varnothing),
\qquad
C^*(E):=C^*(E,\operatorname{reg}(E)),
\]
are called the \emph{Toeplitz graph $C^*$-algebra} and the
\emph{graph $C^*$-algebra} of $E$, respectively.
\end{definition}
We refer the reader to~\cite[\S 10.1]{Palmer} for an extensive study of enveloping $C^*$-algebras, or to~\cite[\S 5.2]{AASM} for the discussion of the particular case of the Leavitt path algebra. The canonical $*$-homomorphism $L_{\mathbb C}(E)\to C^*(E)$ is injective (see, e.g.~\cite[Proposition~3.1]{AT}), and we identify $L_{\mathbb C}(E)$ with its dense image. Next, we state the analog of Theorem~\ref{cohnleavitt} (its proof can be found in~\cite[Theorem~3.7]{MT}).
\begin{theorem}\label{cstarrelative}
Let $(E,R)$ be a relative graph. Then
\[
C^*(E,R)\cong C^*(E_R)
\]
as $C^*$-algebras.
\end{theorem}

In what follows, we write $v$, $e$, and $e^*$ to mean $[\chi_v]$, $[\chi_e]$, and $[\chi_{e^*}]$, respectively. With this convention, $C_k^R(E)$ can be equivalently defined as the universal $k$-algebra generated by the elements corresponding to vertices, edges, and ghost edges satisfying the relations (CK1) and (CK2) along with the path-algebra relations
\begin{equation}\label{pathalgebrarel}
vw=\delta_{v,w}v,
\qquad v,w\in E^0,\qquad s_{\bar E}(a)a
=a
=ar_{\bar E}(a),
\qquad a\in\bar E^1.
\end{equation}
Furthermore, the relative graph $C^*$-algebra $C^*(E,R)$ can be realized as the universal $C^*$-algebra generated by mutually orthogonal projections $\{P_v:v\in E^0\}$ and partial isometries $\{S_e:e\in E^1\}$ with mutually orthogonal ranges satisfying the relations analogous to (CK1), (CK2), and the path-algebra relations~\eqref{pathalgebrarel}.

We denote the canonical isomorphism of Theorem~\ref{cohnleavitt} by $\Theta_{E,R}:C_k^R(E)\to L_k(E_R)$. On the generators it is given by
\begin{equation}\label{Theta1}
\Theta_{E,R}(v):=
\begin{cases}
v+v', & v\in\operatorname{reg}(E)\setminus R,\\
v, & \text{otherwise},
\end{cases}
\qquad v\in E^0,
\end{equation}
and, for $e\in E^1$, by
\begin{equation}\label{Theta2}
\Theta_{E,R}(e):=
\begin{cases}
e+e', & r_E(e)\in\operatorname{reg}(E)\setminus R,\\
e, & \text{otherwise},
\end{cases}
\qquad
\Theta_{E,R}(e^*)=
\begin{cases}
e^*+(e')^*, & r_E(e)\in\operatorname{reg}(E)\setminus R,\\
e^*, & \text{otherwise}.
\end{cases}
\end{equation}

\subsection{Contravariant functoriality of graph algebras}

Let $(E,R)$ be a relative graph and let $k$ be a field. The relative Cohn path algebra $C_k^R(E)$ has a natural 
$\mathbb Z$-grading obtained by assigning degree $0$ to vertices, degree $1$ to edges, and degree
$-1$ to ghost edges. For $R=\operatorname{reg}(E)$, this gives the natural $\mathbb Z$-grading on the Leavitt path 
algebra $L_k(E)$. 
The introduction of the admissible category of graphs is motivated by the following result~\cite[Theorem~4.5]{th-24}.
\begin{theorem}\label{leavitfunct}
    Let $E$ and $F$ be graphs, let $\varphi:E\to F$ be an admissible graph homomorphism, and $k$ be a field. The assignments
    \[
    E\longmapsto L_k(E),\qquad \varphi\longmapsto \varphi^*,
    \]
    where $\varphi^*:L_k(F)\longrightarrow L_k(E)$ is the $\mathbb{Z}$-graded homomorphism given on the generators by the formulas
   \[
        \varphi^*(w):=\sum_{\varphi^0(v)=w}v,\quad w\in F^0,\qquad \varphi^*(x):=\sum_{\varphi^1(e)=x}e, \qquad \varphi^*(x^*):=\sum_{\varphi^1(e)=x}e^*,\quad x\in F^1,
   \]
    give rise to a contravariant functor from the admissible category of graphs to the category of $\mathbb{Z}$-graded algebras and graded homomorphisms.
\end{theorem}
Note that properness of $\varphi$ ensures that the sums defining $\varphi^*$ are finite. In the proof, the graph 
homomorphism property, target bijectivity, and regularity correspond to the path-algebra relations, (CK1), and (CK2), 
respectively.

Every relative graph $C^*$-algebra $C^*(E,R)$ admits a \emph{gauge action} of the circle group $\mathbb T$, which is given on the generators by
\begin{equation}\label{gaugeact}
P_v\longmapsto P_v,\qquad
S_e\longmapsto \lambda S_e,
\qquad v\in E^0,\quad e\in E^1,\quad \lambda\in\mathbb T.
\end{equation}
These assignments preserve the defining relations and give a continuous action. On the dense $*$-subalgebra
$C_{\mathbb C}^R(E)$, the action multiplies each homogeneous element of degree $n$ by $\lambda^n$.
For $R=\operatorname{reg}(E)$, this is the gauge action on $C^*(E)$ and the natural $\mathbb Z$-grading on 
$L_{\mathbb C}(E)$.

In contrast with the classification of ideals, the contravariant functoriality for graph $C^*$-algebras is a consequence 
of the above theorem (see~\cite[Corollary~4.8]{th-24}; cf.~\cite[Proposition~2.9 and 2.10]{katsura2}).
\begin{corollary}\label{cstarfunct}
    Let $E$ and $F$ be graphs and let $\varphi:E\to F$ be an admissible graph homomorphism. The assignments
    \[
    E\longmapsto C^*(E),\qquad \varphi\longmapsto\varphi^*,
    \]
    where $\varphi^*:C^*(F)\to C^*(E)$ is the gauge-equivariant $*$-homomorphism given on the generators by the formulas
    \[
    \varphi^*(P_w):=\sum_{\varphi^0(v)=w}P_v,\quad w\in F^0,\qquad
    \varphi^*(S_x):=\sum_{\varphi^1(e)=x}S_e\,,\quad x\in F^1,
    \]
    give rise to a contravariant functor from the admissible category of graphs to the category of $C^*$-algebras equipped with $\mathbb{T}$-actions and $\mathbb{T}$-equivariant $*$-homomorphisms.
\end{corollary}

\subsection{Ideals and quotients}\label{idealquot}

Let $(E,R)$ be a relative graph, let $k$ be a field, and let $I$ be a two-sided ideal of $C_k^R(E)$. Set
\[
X_I^0:=\{v\in E^0:v\notin I\}.
\]
In the proof of Theorem~\ref{31}, we use two properties of $X_I^0$: it is positively invariant, and every vertex in
$X_I^0\cap R$ emits an edge whose range belongs to $X_I^0$. Both properties follow by adapting the proof of
\cite[Lemma~2.3]{AAP} to the relative setting. The argument for positive invariance is unchanged, and for the second
property, the Cuntz--Krieger relation (CK2) is used only at vertices in $R$. Indeed, if $s_E(e)\in I$, then 
$r_E(e)=e^*s_E(e)e\in I$, proving that $X_I^0$ is positively invariant. For the second
property, if every edge $e$ emitted by $v\in X_I^0\cap R$ had $r_E(e)\in I$, then each term $ee^*=e\,r_E(e)e^*$
would belong to $I$. The Cuntz--Krieger relation (CK2) at $v$ would then give $v\in I$, contrary to $v\in X_I^0$.

The following theorem follows from~\cite[Lemma~4.5]{LO}
and is expressed in terms of the positively invariant
subset $X^0$.

\begin{theorem}\label{vertexquotient}
Let $(E,R)$ be a relative graph and let $k$ be a field.
Let $X^0\subseteq E^0$ be positively invariant and let $X$
be the associated subgraph. Assume that every vertex in
$X^0\cap R$ emits an edge whose range belongs to $X^0$.
Set
\[
T:=X^0\cap R
\qquad\text{and}\qquad
J:=\langle v:v\in E^0\setminus X^0\rangle.
\]
Then $T\subseteq\operatorname{reg}(X)$ and there is a
canonical graded isomorphism
\[
C_k^R(E)/J\cong C_k^T(X).
\]
\end{theorem}
The composition of the quotient map with the above isomorphism sends the generators indexed by vertices and edges of 
$X$ to their counterparts in $C_k^T(X)$ and all the remaining generators to zero.

\section{Contravariant functoriality in the relative setting}

Theorem~\ref{leavitfunct} applies to the Leavitt path algebras, which (according to Definition \ref{relativecohn}) are 
special cases of the relative Cohn path algebras. In this section, we generalize that theorem to obtain 
a~contravariant functor from the admissible category of relative graphs to the category of 
algebras. This could be done by directly rewriting the proof of~\cite{HT}. However, here we take a different route of 
independent interest. We first show that the assignment $(E,R)\mapsto E_R$ gives rise to a functor between admissible 
categories of relative graphs and graphs, then compose that functor with the functor from Theorem \ref{leavitfunct}.

\subsection{From relative graphs to graphs}

The class of relative graphs is naturally wider than the class of graphs. Recall that to each relative graph $(E,R)$ 
we associate the graph $E_R$. Here we show that this construction is functorial. The following lemma is crucial in the 
construction of such a functor.

\begin{lemma} \label{22.5}
    Let $\varphi: (E, A) \rightarrow (F, B)$ be an admissible relative graph homomorphism. Then the pair $(\Phi^0,\Phi^1)$ defined by the formulas
\begin{align}\label{Phiform}
\Phi^0(v) &= \begin{cases}
(\varphi^0(v))', & |s_E^{-1}(v)| = 0 \text{ and } 0 < |s_F^{-1}(\varphi^0(v))| < \infty, \\ \varphi^0(v), & \text{otherwise},
\end{cases} \qquad v \in E^0,\\
\Phi^0(v') &= \begin{cases}
(\varphi^0(v))', &  |s_F^{-1}(\varphi^0(v))| < \infty, \\ \varphi^0(v), & \text{otherwise},
\end{cases} \qquad v' \in E_A^0\backslash E^0,\nonumber\\
\Phi^1(e) &= \begin{cases}
(\varphi^1(e))', & |s_E^{-1}(r_E(e))| = 0 \text{ and } 0 < |s_F^{-1}(\varphi^0(r_E(e)))| < \infty, \\ \varphi^1(e), & \text{otherwise},
\end{cases} \qquad e \in E^1,\nonumber\\
\Phi^1(e') &= \begin{cases}
(\varphi^1(e))', & |s_F^{-1}(\varphi^0(r_E(e)))| < \infty, \\ \varphi^1(e), & \text{otherwise},
\end{cases} \qquad e' \in E_A^1\backslash E^1,\nonumber
\end{align}
gives rise to an admissible graph homomorphism $\Phi:E_A\to F_B$.
\end{lemma}
\begin{proof}
    We divide the proof into three steps.  First, we show that $\Phi$ is well defined, then we prove it is a graph 
    homomorphism, and finally we demonstrate its admissibility.

    For starters, we check whether the formulas~\eqref{Phiform} are well defined. It suffices to prove that whenever 
    $\Phi$ assigns an element to a primed element, then that primed element exists in $F_B$. We do it case by case:
    \begin{enumerate}
        \item If $v \in E^0$ then $\Phi^0$ assigns $v$ to $\varphi^0(v)'$ only if $|s_E^{-1}(v)| = 0$ and $0 <  |s_F^{-1}(\varphi^0(v))| < \infty$. In such a case, $v$ is a sink in $E$ and $\varphi^0(v)$ is regular in $F$. Hence, $\varphi^0(v) \notin B$. Indeed, if $\varphi^0(v) \in B$, then $v \in A$, which is impossible because $v$ is not regular. Since $\varphi^0(v)$ is regular but not in~$B$, the primed element $(\varphi^0(v))'\in F_B$ by construction.
        \item If $v' \in E_A^0\backslash E^0$ then $\Phi^0$ assigns $v'$ to $\varphi^0(v)'$ only if $|s_F^{-1}(\varphi^0(v))| < \infty$. By construction, $v$ is regular in~$E$, which implies that $\varphi^0(v)$ cannot be a sink. Hence, we conclude that $\varphi^0(v)$ is regular in $F$. Again, we claim that $\varphi^0(v) \notin B$. Indeed, suppose that $\varphi^0(v) \in B$. Then $v \in A$, which contradicts the existence of $v'$. Since $\varphi^0(v)$ is regular and $\varphi^0(v) \notin B$, the primed element $(\varphi^0(v))'\in F_B$ by construction.
        \item In either case, $e \in E^1$ or $e'\in E_A^1\setminus E^1$, the conditions for $\Phi^1$ to assign a primed edge to a~given edge are put on the target vertices in the same way as for $\Phi^0$, so the above arguments apply. 
    \end{enumerate}
    We conclude that $\Phi$ is well defined.

    Next, we show that $\Phi$ is a graph homomorphism. First, for the source preservation, there are two cases, depending on whether the edge is original or primed:
    \begin{enumerate}
        \item $e \in E^1$: By definition, $s_{E_A}(e) = s_E(e)$. Since $|s_E^{-1}(s_E(e))| > 0$, $\Phi^0(s_{E_A}(e)) = \varphi^0(s_E(e))$. On the other hand, $s_{F_B}(\Phi^1(e)) = s_F(\varphi^1(e))$ (since both the original and the copy of $\varphi^1(e)$ have the same source), and $s_F(\varphi^1(e)) = \varphi^0(s_E(e))$ because $\varphi$ is itself a homomorphism. Both sides are thus equal to $\varphi^0(s_E(e))$.
        \item $e' \in E_A^1\backslash E^1$: Since $s_{E_A}(e')=s_E(e)$, the above reasoning holds.
    \end{enumerate}
 For the range preservation, we need to consider a total of four cases:
    \begin{enumerate}
        \item If $e \in E^1$ then  $r_{E_A}(e) = r_E(e)$ and we consider two cases:
        \begin{enumerate}
            \item If $|s_E^{-1}(r_E(e))| = 0$ and $0 < |s_F^{-1}(\varphi^0(r_E(e)))| < \infty$ then $\Phi^0(r_{E_A}(e)) = (\varphi^0(r_E(e)))'$. In this case, $\Phi^1(e) = (\varphi^1(e))'$ and $r_{F_B}((\varphi^1(e))') = (\varphi^0(r_E(e)))'$.
            \item Otherwise, we get $\Phi^0(r_{E_A}(e)) = \varphi^0(r_E(e))$ and $\Phi^1(e) = \varphi^1(e)$. Therefore, we obtain that $r_{F_B}(\varphi^1(e)) = \varphi^0(r_E(e))$.
        \end{enumerate}
        \item If $e' \in E_A^1\backslash E^1$ then $r_{E_A}(e') = (r_E(e))'$ and we consider two cases:
        \begin{enumerate}
            \item If $|s_F^{-1}(\varphi^0(r_E(e)))| < \infty$ then $\Phi^0((r_E(e))') = (\varphi^0(r_E(e)))'$. At the same time, we have equalities $\Phi^1(e') = (\varphi^1(e))'$ and $r_{F_B}((\varphi^1(e))') = (\varphi^0(r_E(e)))'$. 
            \item Otherwise, $\Phi^0((r_E(e))') = \varphi^0(r_E(e))$, $\Phi^1(e') = \varphi^1(e)$, and $r_{F_B}(\varphi^1(e)) = \varphi^0(r_E(e))$.
        \end{enumerate}
    \end{enumerate}
    Since all the needed equalities hold, $\Phi$ is a graph homomorphism. 
    
    It remains to show that $\Phi$ is admissible. To prove properness, note that, for any $v \in F^0$, the only 
    elements of $E_A^0$ that can be mapped to $v$ by $\Phi^0$ are the elements of $(\varphi^0)^{-1}(v)$ and their 
    potential copies. Since $\varphi$ is proper and each original element can have at most one copy, we get the 
    inequality
    \[
    |(\Phi^0)^{-1}(v)| \leq 2|(\varphi^0)^{-1}(v)| < \infty.
    \]
    Similarly, for any $v' \in F_B^0\setminus F^0$, only the same elements as above can map to it and, therefore, 
    $|(\Phi^0)^{-1}(v')| < \infty$. The same reasoning works for the edges, proving that $\Phi$ is proper. Next, we 
    show the regularity of $\Phi$. Since we already established that $\Phi$ is proper, infinite emitters in $E_A^0$ 
    must be mapped to infinite emitters in $F_B^0$. If $v \in E^0$ is a sink, then $\Phi^0(v) = \varphi^0(v)$ if 
    $\varphi^0(v)$ is not regular, and $\Phi^0(v) = \varphi^0(v)'$ otherwise. However, $\varphi^0(v)'$ is always a 
    sink. For any $v' \in E_A^0\backslash E^0$, it is mapped to a sink $\varphi^0(v)'$ if $\varphi^0(v)$ is regular 
    and to $\varphi^0(v)$ otherwise. Therefore, all singular vertices are mapped to singular vertices by $\Phi^0$, 
    which confirms regularity of $\Phi$. Finally, we show the target bijectivity, i.e., that for any edge 
    $x \in F_B^1$, the function 
    \begin{equation}\label{tbmap}
     (\Phi^1)^{-1}(x)\ni e\longmapsto r_{E_A}(e)\in (\Phi^0)^{-1}(r_{F_B}(x))   
    \end{equation}
    is a bijection. For each $w\in E_A^0$, the edges ending at $w$ are indexed by the edges of $E$ ending at the 
    original vertex corresponding to $w$. The same holds for the edges ending at $\Phi^0(w)$ in $F_B$. Under these 
    identifications, the formulas~\eqref{Phiform} show that $\Phi^1$ sends the edge indexed by $e\in E^1$ to the edge 
    indexed by $\varphi^1(e)\in F^1$. Since $\varphi$ is target  bijective, $\Phi^1$ gives a bijection from the edges 
    ending at $w$ to the edges ending at $\Phi^0(w)$. Consequently, for each $w\in(\Phi^0)^{-1}(r_{F_B}(x))$, there is 
    exactly one edge ending at $w$ that maps to $x$. Thus the map~\eqref{tbmap} is a bijection.
\end{proof}

We can now prove that the assignment $(E,A)\mapsto E_A$ is functorial. For an admissible relative graph homomorphism
$\varphi$, we write $\Phi_\varphi$ for the graph homomorphism constructed in Lemma~\ref{22.5}.

\begin{theorem}\label{23}
The assignments
\[
(E,A)\longmapsto E_A,\qquad
\varphi\longmapsto\Phi_\varphi
\]
define a covariant functor from the admissible category of relative graphs to the admissible category of graphs.
\end{theorem}

\begin{proof}
Lemma~\ref{22.5} shows that $\Phi_\varphi$ is an admissible graph homomorphism. For the identity on $(E,A)$, the
formulas~\eqref{Phiform} fix every original and primed vertex and edge, so 
$\Phi_{\mathrm{id}_{(E,A)}}=\mathrm{id}_{E_A}$.

Let $\varphi:(E,A)\to(F,B)$ and $\psi:(F,B)\to(G,C)$ be admissible relative graph homomorphisms. To prove that
\[
\Phi_{\psi\circ\varphi}=\Phi_\psi\circ\Phi_\varphi\,,
\]
we show that both maps agree on vertices and edges. Let $u\in E_A^0$ be either an original vertex $v$ or its primed
copy $v'$, and put $w:=\psi^0(\varphi^0(v))$. By the formulas~\eqref{Phiform}, both maps send $u$ to $w$ or to $w'$. 
If $w'$ does not exist, both maps send $u$ to~$w$. If $w'$ exists, then $w$ is regular in $G_C$ and $w'$ is a sink. 
Both maps are admissible, so if $u$ is a sink, neither map can send it
to the regular vertex $w$. If $u$ emits an edge, neither map can send it to the sink $w'$. Thus the two maps agree on
vertices. Now let $x\in E_A^1$ be either an original edge $e$ or its primed copy $e'$. By the 
formulas~\eqref{Phiform}, both maps send $x$ to $\psi^1(\varphi^1(e))$ or to its primed copy. These two edges,
when both exist, have different ranges. Since the maps agree on vertices and preserve ranges, they send $x$ to the same
edge. This proves the desired equality.
\end{proof}

Recall that, for locally small categories $\mathcal C$ and $\mathcal D$ (i.e., categories in which the morphisms 
between any two fixed objects form a set), a functor $\mathsf{L}:\mathcal C\to\mathcal D$ is called {\em left adjoint}
to a functor $\mathsf{R}:\mathcal D\to\mathcal C$ if, for every $X\in{\rm ob}(\mathcal C)$ and 
$Y\in{\rm ob}(\mathcal D)$, there is a bijection
\[
{\rm mor}_{\mathcal D}(\mathsf{L}(X),Y)
\cong
{\rm mor}_{\mathcal C}(X,\mathsf{R}(Y))
\]
that respects composition in both variables. The following proposition constructs a left adjoint
to the functor from Theorem~\ref{23}.
\begin{proposition}\label{relativegraphadjunction}
The assignments
\[
D\longmapsto(D,\operatorname{reg}(D)),\qquad
\varphi\longmapsto\varphi
\]
define a covariant functor from the admissible category of graphs to the admissible category of relative graphs. This 
functor is left adjoint to the functor of Theorem~\ref{23}.
\end{proposition}
\begin{proof}
Let $\varphi:D\to F$ be an admissible graph homomorphism. Since $\varphi$ is regular, we have
\[
(\varphi^0)^{-1}(\operatorname{reg}(F))
\subseteq\operatorname{reg}(D).
\]
Since $\varphi$ is also proper and target bijective, it is an admissible relative graph homomorphism from
$(D,\operatorname{reg}(D))$ to $(F,\operatorname{reg}(F))$. The assignment preserves identities and composition because
it leaves the underlying graph homomorphisms unchanged. Thus we obtain a functor from the admissible category of 
graphs to the admissible category of relative graphs.

Let $(E,R)$ be a relative graph and let ${\rm pr}_R:E_R\to E$
be a graph homomorphism defined by mapping the original vertices and edges to themselves and by sending each primed 
vertex and edge to its original. Next, we treat ${\rm pr}_R$ as a relative graph homomorphism 
$(E_R,\operatorname{reg}(E_R))\to(E,R)$. Clearly ${\rm pr}_R$ is proper because its vertex and edge fibres have at 
most two elements. It is target bijective because each edge $e\in E$ has exactly one preimage ending at each preimage 
of $r_E(e)$. Finally, each vertex in $R$ has no primed copy and remains regular in $E_R$. Thus ${\rm pr}_R$ is an 
admissible relative graph homomorphism.

For each graph $D$, the assignment $\varphi\mapsto{\rm pr}_R\circ\varphi$ gives a one-to-one correspondence between
admissible graph homomorphisms $\varphi:D\to E_R$ and admissible relative graph homomorphisms 
$(D,\operatorname{reg}(D))\to(E,R)$. Indeed, since $D_{{\rm reg}(D)}=D$, for any such admissible relative homomorphism 
$\theta:(D,\operatorname{reg}(D))\to(E,R)$, the induced map $\Phi_\theta:D\to E_R$ from Lemma~\ref{22.5} satisfies
${\rm pr}_R\circ\Phi_\theta=\theta$ by definition (see the formulas~\eqref{Phiform}). Conversly, let 
$\varphi:D\to E_R$ be admissible and let $v={\rm pr}_R^0(\varphi^0(d))$ for $d\in D^0$. If $v$ has no primed copy, 
then $\varphi^0(d)=v$. Otherwise, $v$ is regular in $E_R$ and $v'$ is a sink. If $d$ is a sink, regularity of 
$\varphi$ rules out $\varphi^0(d)=v$, so $\varphi^0(d)=v'$. If $d$ emits an edge, it must map to $v$, since $v'$ is a 
sink. The edge images are then determined by their images under ${\rm pr}_R$ and their ranges, since an
original edge and its primed copy have distinct ranges. Furthermore, for every admissible relative graph homomorphism
$\psi:(E,R)\to(F,S)$, the formulas~\eqref{Phiform} give
\[
{\rm pr}_S\circ\Phi_\psi=\psi\circ{\rm pr}_R.
\]
Hence, the aforementioned one-to-one correspondence respects composition in the relative graph variable. 
The correspondence respects composition in the graph variable by associativity of composition with
${\rm pr}_R$. This proves the adjunction.
\end{proof}

\begin{remark}
The proof of Proposition~\ref{relativegraphadjunction} provides a universal characterization of the homomorphism
constructed in Lemma~\ref{22.5}. Namely, given an admissible relative graph homomorphism $\varphi:(E,A)\to(F,B)$,
the homomorphism $\Phi_\varphi:E_A\to F_B$ is the unique admissible graph homomorphism satisfying
\[
{\rm pr}_B\circ\Phi_\varphi=\varphi\circ{\rm pr}_A.
\]
Alternatively, one could construct the functor of Theorem~\ref{23} by first establishing the universal
property of the maps ${\rm pr}_R$. The functoriality would then follow directly from the uniqueness of the lifts.
\end{remark}

\begin{theorem}\label{24}
Let $k$ be a field. The assignment
\[
(E,A)\longmapsto C_k^A(E)
\]
defines a contravariant functor from the admissible category of relative graphs to the
category of $\mathbb{Z}$-graded $k$-algebras and graded homomorphisms.
\end{theorem}

\begin{proof}
Composing the covariant functor of Theorem~\ref{23} with the contravariant functor of Theorem~\ref{leavitfunct} gives 
the assignments
\[
(E,A)\longmapsto L_k(E_A),\qquad
\varphi\longmapsto\Phi_\varphi^*.
\]
Let $\Theta_{E,A}:C_k^A(E)\to L_k(E_A)$ denote the isomorphism
of Theorem~\ref{cohnleavitt}. It is straightforward to check that this isomorphism preserves the grading. 
The desired functor sends an admissible relative graph homomorphism
$\varphi:(E,A)\to(F,B)$ to
\[
\Theta_{E,A}^{-1}\circ\Phi_\varphi^*\circ\Theta_{F,B}
\colon C_k^B(F)\longrightarrow C_k^A(E).
\]
\end{proof}
For an admissible relative graph homomorphism $\varphi:(E,A)\to(F,B)$, the induced homomorphism
$\varphi^*:C_k^B(F)\to C_k^A(E)$ is given on the generators by
\[
\varphi^*(w)=\sum_{\varphi^0(v)=w}v,\quad w\in F^0,
\qquad
\varphi^*(x)=\sum_{\varphi^1(e)=x}e,\qquad
\varphi^*(x^*)=\sum_{\varphi^1(e)=x}e^*,\quad x\in F^1.
\]
Indeed, $\Theta_{F,B}$ sends each generator of $C_k^B(F)$ to the generator of $L_k(F_B)$ with the same index, plus
the generator indexed by its primed copy when it exists. By the formulas~\eqref{Phiform}, the preimages under 
$\Phi_\varphi$ of an original vertex or edge and its primed copy, when present, are precisely the corresponding 
preimages under $\varphi$ together with all their primed copies in $E_A$. Applying $\Theta_{E,A}^{-1}$ sends the sum 
of an original generator and its primed copy, or the original generator alone if no primed copy exists, to the 
corresponding generator of $C_k^A(E)$. The same argument applies to the ghost edges.

\begin{corollary}\label{25}
The assignment $(E,A)\mapsto C^*(E,A)$ defines a contravariant functor from the category of relative graphs and 
admissible relative graph homomorphisms to the category of $C^*$-algebras equipped with $\mathbb T$-actions and 
$\mathbb T$-equivariant $*$-homomorphisms.
\end{corollary}
\begin{proof}
For $k=\mathbb C$, the isomorphisms $\Theta_{E,A}$ in the proof of Theorem~\ref{24} preserve the involution and the
grading, as does $\Phi_\varphi^*$. Thus the induced map $C_{\mathbb C}^B(F)\to C_{\mathbb C}^A(E)$ is a graded
$*$-homomorphism. By the universal property of the enveloping $C^*$-algebras, it extends uniquely to a $*$-homomorphism
$C^*(F,B)\to C^*(E,A)$. Since the algebraic map preserves the grading, its extension intertwines the gauge actions.
The extensions preserve identities and composition by uniqueness, so they define the desired contravariant functor.
\end{proof}

\section{Coequalizers from equalizers}

In a given category~$\mathcal{C}$, an \emph{equalizer} of morphisms $\alpha,\beta\in{\rm mor}_{\mathcal{C}}(F,G)$
is an object-morphism pair $(E\in{\rm ob}(\mathcal{C}),\eta\in{\rm mor}_{\mathcal{C}}(E,F))$ such that
$\alpha\circ\eta=\beta\circ\eta$ and the following universal property holds: for every object
$D\in{\rm ob}(\mathcal{C})$ and morphism $\theta\in{\rm mor}_{\mathcal{C}}(D,F)$ satisfying
$\alpha\circ\theta=\beta\circ\theta$, there exists a unique morphism $\rho:D\rightarrow E$ such that
$\eta\circ\rho=\theta$. In other words, the pair $(E,\eta)$ renders the diagram
\begin{equation}\label{equniv}
\begin{tikzcd}[column sep=large, row sep=large]
E \arrow[r, "\eta"]
  & F \arrow[r, shift left, "\alpha"]
      \arrow[r, shift right, "\beta"']
  & G \\
D \arrow[u, dashed, "\exists!\rho"]
  \arrow[ur, "\theta"']
  & &
\end{tikzcd}
\end{equation}
commutative. We define a \emph{coequalizer} analogously, except for reversing the directions of all morphisms.
Basic results on equalizers and coequalizers can be found in~\cite{ML}. Here we study equalizers
in the category of graphs and admissible graph homomorphisms and their relation to coequalizers in the category of 
algebras.

\subsection{Equalizers in the category of graphs}

We begin by describing equalizers in the category of graphs and graph homomorphisms. In the category
of sets, the equalizer of maps $f,g:X\to Y$ is the set $\{x\in X~:~f(x)=g(x)\}$ together with its natural
inclusion into $X$. Therefore, a natural candidate for an equalizer in the category of graphs is defined
as follows. Let $F$ and $G$ be graphs and let $\alpha,\beta:F\rightarrow G$ be graph homomorphisms.
We define the graph $E$ by
\begin{equation}\label{ordequal1}
E^0:=\{v\in F^0:\alpha^0(v)=\beta^0(v)\},\qquad
E^1:=\{e\in F^1:\alpha^1(e)=\beta^1(e)\},
\end{equation}
with source and range maps
\begin{equation}\label{ordequal2}
s_E(e):=s_F(e),\qquad
r_E(e):=r_F(e),\qquad
e\in E^1.
\end{equation}
The pair $(E,\eta)$, where $\eta:E\rightarrow F$ is the natural inclusion, is an equalizer of $\alpha$
and $\beta$ in the category of graphs and graph homomorphisms. However, the following two examples
show that even when $\alpha$ and $\beta$ are admissible graph homomorphisms, the aforementioned graph homomorphism 
$\eta$ need not be admissible.

\begin{example}\label{28.2}
Consider the following graph homomorphisms:
\begin{equation}
\begin{tikzcd}[column sep=large, ampersand replacement=\&]
\begin{tikzpicture}[
  baseline=(v.center),
  vertex/.style={circle,fill=black,minimum size=6pt,inner sep=0pt}
]
  \node[vertex,label=below:$v$] (v) at (0,0) {};
\end{tikzpicture}
\arrow[r,"\eta"]
\&
\begin{tikzpicture}[
  baseline=(v.center),
  vertex/.style={circle,fill=black,minimum size=6pt,inner sep=0pt}
]
  \node[vertex,label=below:$v_1$] (v1) at (-1,1) {};
  \node[vertex,label=below:$v_2$] (v2) at (-1,-1) {};
  \node[vertex,label=below:$v$] (v) at (1,0) {};
  \draw[->] (v1) -- node[above] {$e_1$} (v);
  \draw[->] (v2) -- node[below] {$e_2$} (v);
\end{tikzpicture}
\arrow[r,shift left=1ex,"\alpha"]
\arrow[r,shift right=1ex,"\beta"']
\&
\begin{tikzpicture}[
  baseline=(w.center),
  vertex/.style={circle,fill=black,minimum size=6pt,inner sep=0pt}
]
  \node[vertex,label=below:$w_1$] (w1) at (-1,1) {};
  \node[vertex,label=below:$w_2$] (w2) at (-1,-1) {};
  \node[vertex,label=below:$w$] (w) at (1,0) {};
  \draw[->] (w1) -- node[above] {$f_1$} (w);
  \draw[->] (w2) -- node[below] {$f_2$} (w);
\end{tikzpicture}
\end{tikzcd}.
\end{equation}
The homomorphisms $\alpha$ and $\beta$ are defined by the formulas
\[
\alpha^0(v)=\beta^0(v)=w,
\]
\[
\alpha^0(v_1)=w_1,\quad
\alpha^0(v_2)=w_2,\quad
\alpha^1(e_1)=f_1,\quad
\alpha^1(e_2)=f_2,
\]
\[
\beta^0(v_1)=w_2,\quad
\beta^0(v_2)=w_1,\quad
\beta^1(e_1)=f_2,\quad
\beta^1(e_2)=f_1.
\]
Both $\alpha$ and $\beta$ are admissible graph homomorphisms. However, the inclusion $\eta:E\rightarrow F$ is not 
target bijective. Indeed, we have that
\[
(\eta^1)^{-1}(e_1)=\varnothing
\quad\text{and}\quad
(\eta^0)^{-1}(r_F(e_1))=\{v\}.
\]
\end{example}

\begin{example}\label{28.1}
Consider the following graph homomorphisms:
\[
\begin{tikzcd}[column sep=large, ampersand replacement=\&]
\begin{tikzpicture}[
  baseline=(v1.center),
  vertex/.style={circle,fill=black,minimum size=6pt,inner sep=0pt}
]
  \node[vertex,label=below:$v_1$] (v1) at (0,0) {};
\end{tikzpicture}
\arrow[r,"\eta"]
\&
\begin{tikzpicture}[
  baseline=(v1.center),
  vertex/.style={circle,fill=black,minimum size=6pt,inner sep=0pt}
]
  \node[vertex,label=below:$v_1$] (v1) at (0,0) {};
  \node[vertex,label=below:$v_2$] (v2) at (2,0) {};
  \draw[->] (v1) -- node[above] {$e$} (v2);
\end{tikzpicture}
\arrow[r,shift left=1ex,"\alpha"]
\arrow[r,shift right=1ex,"\beta"']
\&
\begin{tikzpicture}[
  baseline=(w1.center),
  vertex/.style={circle,fill=black,minimum size=6pt,inner sep=0pt}
]
  \node[vertex,label=below:$w_1$] (w1) at (0,0) {};
  \node[vertex,label=below:$w_2$] (w2) at (2,1) {};
  \node[vertex,label=below:$w_3$] (w3) at (2,-1) {};
  \draw[->] (w1) -- node[above] {$f_1$} (w2);
  \draw[->] (w1) -- node[below] {$f_2$} (w3);
\end{tikzpicture}
\end{tikzcd}.
\]
The homomorphisms $\alpha$ and $\beta$ are defined by the formulas
\[
\alpha^0(v_1)=\beta^0(v_1)=w_1,\quad
\alpha^0(v_2)=w_2,\quad
\alpha^1(e)=f_1,\quad
\beta^0(v_2)=w_3,\quad
\beta^1(e)=f_2.
\]
Both $\alpha$ and $\beta$ are admissible graph homomorphisms. However, the inclusion
$\eta:E\rightarrow F$ is not regular. Indeed, the vertex $v_1$ is a sink in $E$,
whereas its image is a regular vertex in $F$.
\end{example}

It is important to note that the above examples do not disprove the existence of an equalizer in the admissible
category of graphs. They show that the equalizer in the category of graphs and graph homomorphisms need not be
an equalizer in the admissible category. We first construct
equalizers in the admissible category of relative graphs and then use this construction to obtain equalizers in
the admissible category of graphs.

\begin{theorem}\label{equalizer}
The admissible category of relative graphs has equalizers.
\end{theorem}
\begin{proof}
Let $\alpha,\beta:(F,R)\to(G,S)$ be admissible relative graph homomorphisms. We construct a~relative graph $(E,T)$
and a relative graph homomorphism $\eta:(E,T)\to(F,R)$ using positively invariant subsets of $F^0$. To this end, set
\[
A:=
\left\{
v\in F^0~:~\alpha^0(v)=\beta^0(v)~\text{and}~
\alpha^1(e)=\beta^1(e)
\text{ for every }e\in r_F^{-1}(v)
\right\}.
\]
Next, let $E^0$ be the largest positively invariant subset of $F^0$ contained in $A$ such that every vertex in 
$E^0\cap R$ emits an edge whose range belongs to $E^0$. Such a subset always exists,
but it can be empty. Indeed, the family of subsets of $A$ with these properties is nonempty because it contains the 
empty set. Furthermore, an arbitrary union of positively invariant subsets
is positively invariant. If a vertex in the union belongs to $R$, then it emits an edge whose range belongs to one of 
the subsets containing that vertex, and hence to the union. Thus the union
of all subsets of $A$ with these properties gives the desired set $E^0$.

Now, take the subgraph $E$ of $F$ associated with $E^0$ as defined in Section~\ref{invariantsub}. By the definition of 
$A$, the homomorphisms $\alpha$ and $\beta$ agree on both the vertices and the edges of $E$. Set
\[
T:=E^0\cap R.
\]
By the defining property of $E^0$, every vertex in $T$ emits at least one edge in $E$. Such a vertex emits only 
finitely many edges in $F$, since it belongs to $R\subseteq\operatorname{reg}(F)$,
so it is regular in $E$. This proves that $T\subseteq\operatorname{reg}(E)$. We define $\eta:(E,T)\to(F,R)$ to be the 
natural inclusion. Since $\alpha$ and $\beta$ agree on $E$, we have $\alpha\circ\eta=\beta\circ\eta$.

Now, we prove that the pair $((E,T),\eta)$ is the desired equalizer. First, we verify that $\eta$ is admissible. Since 
both component maps are injective, $\eta$ is proper. To prove the target bijectivity,
pick $e\in F^1$. If $r_F(e)\notin E^0$, both $(\eta^1)^{-1}(e)$ and $(\eta^0)^{-1}(r_F(e))$ are empty.
If $r_F(e)\in E^0$, then $e\in E^1$ by the definition of $E^1$, so these fibres are $\{e\}$ and $\{r_F(e)\}$, 
respectively. In each case, the range map restricts to a bijection between the two fibres. Hence, $\eta$ is target 
bijective. Finally, $(\eta^0)^{-1}(R)=E^0\cap R=T$, so $\eta$ is admissible.

To prove the universal property, let $\theta:(D,U)\to(F,R)$ be an admissible relative graph homomorphism satisfying
$\alpha\circ\theta=\beta\circ\theta$. Set
\[
Y^0:=\theta^0(D^0).
\]
We claim that $Y^0$ is a positively invariant subset of $F^0$ contained in $A$. Indeed, take $v=\theta^0(d)\in Y^0$.
The equality $\alpha\circ\theta=\beta\circ\theta$ gives $\alpha^0(v)=\beta^0(v)$. For every edge
$e\in F^1$ with $r_F(e)=v$, the target bijectivity of $\theta$ gives a unique edge $a\in D^1$ such that
\[
r_D(a)=d\qquad\text{and}\qquad\theta^1(a)=e.
\]
It follows that $\alpha^1(e)=\beta^1(e)$, proving that $v\in A$. Furthermore,
$s_F(e)=\theta^0(s_D(a))\in Y^0$, so $Y^0$ is positively invariant.
If $v\in Y^0\cap R$, admissibility of $\theta$ implies that every vertex $d$ in the preimage of $v$ under $\theta^0$
belongs to $U$ and hence is regular in $D$. Choose an edge emitted by such a vertex. Its image
is an edge emitted by $v$ whose range belongs to $Y^0$.

By the defining property of $E^0$, we obtain that $\theta^0(D^0)\subseteq E^0$. Consequently,
$\theta^1(D^1)\subseteq E^1$, since for every $a\in D^1$ we have $r_F(\theta^1(a))=\theta^0(r_D(a))\in E^0$.
Explicitly, we define $\rho:(D,U)\to(E,T)$ by
\[
\rho^0(d):=\theta^0(d),\qquad
\rho^1(a):=\theta^1(a),\qquad d\in D^0,\quad a\in D^1.
\]
Since the source and range maps of $E$ are the restrictions of those of $F$, $\rho$ is a graph homomorphism. Moreover,
one can directly check that $\eta\circ\rho=\theta$.

It remains to prove that $\rho$ is admissible. Since $\eta\circ\rho=\theta$ and $\eta$ is injective, for each
$i\in\{0,1\}$ and $z\in E^i$, we have
\[
(\rho^i)^{-1}(z)=(\theta^i)^{-1}(\eta^i(z)).
\]
Since the latter set is finite by properness of $\theta$, we conclude that $\rho$ is proper. To prove the 
target-bijectivity condition, take an edge $e\in E^1$ and let $d\in D^0$ satisfy
$\rho^0(d)=r_E(e)$. Since $\theta^0(d)=r_F(e)$, the target bijectivity of $\theta$ gives a unique
edge $a$ ending at $d$ with $\theta^1(a)=e$. Since $\rho^1(a)=\theta^1(a)$, this is the unique edge
ending at $d$ with $\rho^1(a)=e$. Thus $\rho$ is target bijective. Finally, since $T=E^0\cap R$ and
$\theta^0(D^0)\subseteq E^0$, we have that
\[
(\rho^0)^{-1}(T)=(\theta^0)^{-1}(R)\subseteq U.
\]
Therefore, $\rho$ is admissible.

Finally, let $\sigma:(D,U)\to(E,T)$ be any admissible relative graph homomorphism satisfying $\eta\circ\sigma=\theta$.
Since $\eta\circ\sigma=\eta\circ\rho$ and $\eta$ is injective
on both vertices and edges, we have $\sigma=\rho$. Thus $((E,T),\eta)$ is an equalizer of $\alpha$ and $\beta$
in the admissible category of relative graphs.
\end{proof}

We now use general results on adjoint functors to deduce from Theorem~\ref{equalizer} that the admissible category of 
graphs has equalizers.
\begin{corollary}\label{admgrequal}
The admissible category of graphs has equalizers.
\end{corollary}
\begin{proof}
By Proposition~\ref{relativegraphadjunction}, the functor of Theorem~\ref{23} admits a left adjoint. It therefore 
preserves limits by~\cite[Ch.~V, \S~5, Theorem~1]{ML}, and in particular
equalizers. Given admissible graph homomorphisms $\alpha,\beta:F\to G$, view them as admissible relative graph
homomorphisms from $(F,{\rm reg}(F))$ to $(G,{\rm reg}(G))$ and let $((E,T),\eta)$ be their equalizer as constructed in
Theorem~\ref{equalizer}. Since the functor of Theorem~\ref{23} sends these relative graph homomorphisms back to 
$\alpha$ and $\beta$, its image $(E_T,\Phi_\eta)$ of $((E,T),\eta)$
is an equalizer of $\alpha$ and $\beta$ in the admissible category of graphs.
\end{proof}

\begin{corollary}\label{equalnobreak}
Let $\alpha,\beta:F\to G$ be admissible graph homomorphisms, and let $(E,\eta)$ be their equalizer in the category of 
graphs and graph homomorphisms, with $\eta:E\hookrightarrow F$ being the natural
inclusion. Assume that $\eta$ is admissible. Then $(E,\eta)$ is an equalizer in the admissible category of graphs if 
and only if there are no breaking vertices of $F$ relative to $E$.
\end{corollary}

\begin{proof}
Since $\eta$ is admissible, $E^0$ is invariant in $F$ by~\cite[Proposition~3.4]{HT}. Moreover, target bijectivity
of $\eta$ implies that every edge of $F$ ending at a vertex of $E$ belongs to $E$. Thus the set $A$ in the construction
of Theorem~\ref{equalizer} is exactly $E^0$. Indeed, the maps $\alpha$ and $\beta$ agree on every vertex of $E$ and on
every edge ending there, and they disagree on every vertex outside $E$. Since $E^0$ is invariant, the relative 
equalizer constructed in Theorem~\ref{equalizer} is $((E,T),\eta)$, where $T=E^0\cap\operatorname{reg}(F)$.

First, assume that there are no breaking vertices of $F$ relative to $E$. Since 
$\operatorname{reg}(E)\setminus T=B_E$, we have $T=\operatorname{reg}(E)$, $E_T=E$, and $\Phi_\eta=\eta$. By 
Corollary~\ref{admgrequal}, $(E,\eta)=(E_T,\Phi_\eta)$ is an equalizer of $\alpha$ and $\beta$ in the admissible
category of graphs. Conversely, suppose the equalizer in the category of graphs $(E,\eta)$ is also 
an equalizer in the admissible category of graphs, and that $v$ is a breaking 
vertex of $F$ relative to $E$. Then the vertex $v\in\operatorname{reg}(E)\setminus T$, so $E_T$ contains
the primed sink $v'$. The admissible graph homomorphism $\Phi_\eta:E_T\to F$ equalizes $\alpha$ and $\beta$. Hence, the
universal property of $(E,\eta)$ gives an admissible graph homomorphism $\rho:E_T\to E$ satisfying
$\eta\circ\rho=\Phi_\eta$. Since $\eta$ is the inclusion and $\Phi_\eta^0(v')=v$, we have $\rho^0(v')=v$. This 
contradicts regularity of $\rho$, because $v'$ is a sink in $E_T$ whereas $v$
is regular in $E$. Therefore, there are no breaking vertices of $F$ relative to $E$.
\end{proof}

\subsection{Coequalizers of relative graph algebras}

Now that we have constructed equalizers of admissible relative graph homomorphisms, we can consider the following 
problem. We know from Theorem~\ref{24} that there exists a contravariant functor
from the admissible category of relative graphs to the category of algebras. Does this functor transform an equalizer
of admissible relative graph homomorphisms $\alpha$ and $\beta$ into a coequalizer of the algebra
homomorphisms $\alpha^*$ and $\beta^*$? Does the same hold for the contravariant functor from the admissible category of relative graphs to the category of $C^*$-algebras and $*$-homomorphisms given by Corollary~\ref{25}?

First, we prove the result for relative Cohn path algebras and use the colimit-preserving property of the $C^*$-envelope 
functor to conclude the same result for relative graph $C^*$-algebras. 
The general form of coequalizers in the category of algebras is known. Below we state a result,
which is folklore and should be compared with~\cite[p.~65]{ML}.

\begin{theorem}\label{29}
Let $A,B$ be algebras over a field $k$, and let $\alpha^*,\beta^*:A\to B$ be algebra homomorphisms.
The coequalizer of $\alpha^*$ and $\beta^*$ is given by the pair $(B/I,q)$, where
\begin{equation}\label{coequalideal}
I:=\langle\alpha^*(a)-\beta^*(a):a\in A\rangle
\end{equation}
is the two-sided ideal of $B$ generated by the elements $\alpha^*(a)-\beta^*(a)$, $a\in A$,
and $q:B\to B/I$ is the canonical projection.
\end{theorem}

For admissible relative graph homomorphisms $\alpha,\beta:(F,R)\to(G,S)$ with equalizer $((E,T),\eta)$,
we seek an algebra isomorphism
\[
\Phi:C_k^R(F)/I\longrightarrow C_k^T(E)
\]
such that $\Phi\circ q=\eta^*$, where $q:C_k^R(F)\to C_k^R(F)/I$ is the canonical projection and
\[
I:=\langle\alpha^*(a)-\beta^*(a):a\in C_k^S(G)\rangle.
\]
To establish this, it suffices to prove that $\eta^*$ is surjective and $\ker\eta^*=I$. 
We first record that $I$ is graded.

\begin{lemma}\label{30}
Let $\alpha,\beta:(F,R)\to(G,S)$ be admissible relative graph homomorphisms, and consider the homomorphisms
$\alpha^*,\beta^*:C_k^S(G)\to C_k^R(F)$ induced by the functor defined in Theorem~\ref{24}. Then
\[
I:=\langle\alpha^*(a)-\beta^*(a):a\in C_k^S(G)\rangle
\]
is a graded ideal of $C_k^R(F)$.
\end{lemma}
\begin{proof}
For every $a\in C_k^S(G)$, write $a=\sum_n a_n$, where $a_n$ is homogeneous of degree $n$.
Since $\alpha^*$ and $\beta^*$ preserve the grading,
\[
\alpha^*(a)-\beta^*(a)
=\sum_n\bigl(\alpha^*(a_n)-\beta^*(a_n)\bigr),
\]
where each summand is homogeneous and belongs to $I$. Thus $I$ is generated by homogeneous
elements, so it is a graded ideal.
\end{proof}

\begin{theorem}\label{31}
The functor defined in Theorem~\ref{24} transforms equalizers in the admissible category of relative graphs into
coequalizers in the category of $\mathbb{Z}$-graded $k$-algebras and graded algebra homomorphisms.
\end{theorem}
\begin{proof}
Let $\alpha,\beta:(F,R)\to(G,S)$ be admissible relative graph
homomorphisms. Recall that in the proof of Theorem~\ref{equalizer},
$A$ denotes the set of vertices $v\in F^0$ on which $\alpha$
and $\beta$ agree and for which they agree on every edge ending
at $v$. The vertex set $E^0$ of the equalizer $((E,T),\eta)$
is the largest positively invariant subset of $A$ such that
every vertex in $E^0\cap R$ emits an edge whose range belongs
to $E^0$. Next, we consider the graded ideal
\[
J:=\langle v~:~v\in F^0\setminus E^0\rangle.
\]
By the construction of the equalizer, $E$ is the subgraph of $F$
associated with $E^0$ and $T=E^0\cap R$. Hence, we infer from
Theorem~\ref{vertexquotient} that
\[
C_k^R(F)/J\cong C_k^T(E).
\]
The composition of the quotient map with the canonical isomorphism of Theorem~\ref{vertexquotient} agrees with
$\eta^*$ on the vertex, edge, and ghost edge generators. Indeed, it sends the generators indexed by vertices and edges 
of $E$ to their counterparts in $C_k^T(E)$ and all the remaining generators to zero. Hence, $\eta^*$ is surjective and
$\ker\eta^*=J$.

Now, we consider the ideal
\[
I:=\langle\alpha^*(a)-\beta^*(a)~:~a\in C_k^S(G)\rangle.
\]
By Lemma~\ref{30}, $I$ is graded. Let
\[
X_I^0:=\{v\in F^0~:~v\notin I\}.
\]
We aim to show that $I=J$.

From the equation $\alpha\circ\eta=\beta\circ\eta$ and functoriality, we infer that 
$\eta^*\circ\alpha^*=\eta^*\circ\beta^*$. Every generator of $I$ therefore belongs to $\ker\eta^*$,
so $I\subseteq\ker\eta^*=J$. For each $v\in E^0$, the map $\eta^*$ sends the corresponding generator of $C_k^R(F)$
to the nonzero generator associated with $v$ in $C_k^T(E)$. Hence $v\notin J$, and in particular $v\notin I$. 
Therefore, $E^0\subseteq X_I^0$. For the reverse inclusion, we show that $X_I^0\subseteq A$, where $A$ is the subset 
used in the equalizer construction for $\alpha$ and $\beta$. Let $v\in F^0$ satisfy $\alpha^0(v)\ne\beta^0(v)$, and set
$w:=\alpha^0(v)$. From the formulas defining $\alpha^*$ and $\beta^*$, together with the orthogonality of the 
generators associated with the vertices, we obtain that
\[
v\bigl(\alpha^*(w)-\beta^*(w)\bigr)v=v.
\]
Hence $v\in I$, so $v\notin X_I^0$. Similarly, let $e\in F^1$ satisfy $\alpha^1(e)\ne\beta^1(e)$, and set
$f:=\alpha^1(e)$. The formulas defining the induced homomorphisms and the defining relations give
\[
e^*\bigl(\alpha^*(f)-\beta^*(f)\bigr)=r_F(e).
\]
Thus $r_F(e)\in I$, so $r_F(e)\notin X_I^0$. Consequently, every vertex in $X_I^0$ satisfies
$\alpha^0(v)=\beta^0(v)$, and every edge ending at such a vertex satisfies
$\alpha^1(e)=\beta^1(e)$. This proves $X_I^0\subseteq A$. Recall from 
Section~\ref{idealquot} that $X_I^0$ is positively invariant and that every vertex in $X_I^0\cap R$ emits an edge
whose range belongs to $X_I^0$. Since $E^0$ is the largest subset of $A$ satisfying these two conditions, we obtain
$X_I^0\subseteq E^0$. Since $X_I^0=E^0$, the generator associated with each vertex
in $F^0\setminus E^0$ belongs to $I$. These generators span
$J$ as a two-sided ideal, so $J\subseteq I$. Combining the
two inclusions gives $I=J=\ker\eta^*$. 

By Theorem~\ref{29}, the pair $(C_k^R(F)/I,q)$, where $q:C_k^R(F)\to C_k^R(F)/I$ is the quotient map, is a~coequalizer
of $\alpha^*$ and $\beta^*$ in the category of $k$-algebras. Since $I$ is graded, the pair $(C_k^R(F)/I,q)$ is also 
a~coequalizer in the graded category. Since $I=J$, the canonical graded isomorphism of Theorem~\ref{vertexquotient} 
gives $\Phi:C_k^R(F)/I\to C_k^T(E)$. As observed above, $\Phi\circ q=\eta^*$. Therefore, the pair $(C_k^T(E),\eta^*)$
is also a~coequalizer of $\alpha^*$ and $\beta^*$ in the graded category.
\end{proof}

\begin{corollary}\label{leavittcoequalizer}
The functor defined in Theorem~\ref{leavitfunct} transforms equalizers in the admissible category of graphs into
coequalizers in the category of $\mathbb{Z}$-graded $k$-algebras and graded algebra homomorphisms.
\end{corollary}
\begin{proof}
Let $\alpha,\beta:F\to G$ be admissible graph homomorphisms. First, we view them as admissible relative graph 
homomorphisms from $(F,\operatorname{reg}(F))$ to $(G,\operatorname{reg}(G))$.
Let $((E,T),\eta)$ be the equalizer constructed in Theorem~\ref{equalizer}. 
By Corollary~\ref{admgrequal}, the pair $(E_T,\Phi_\eta)$ is an equalizer of $\alpha$ and $\beta$ in
the admissible category of graphs.

We infer from Theorem~\ref{31} that the pair $(C_k^T(E),\eta^*)$ is a coequalizer of the homomorphisms
$\alpha^*,\beta^*:C_k^{\operatorname{reg}(G)}(G)\to C_k^{\operatorname{reg}(F)}(F)$ induced by the functor of
Theorem~\ref{24}, in the category of $\mathbb{Z}$-graded $k$-algebras and graded algebra homomorphisms. Under the 
identifications $C_k^{\operatorname{reg}(F)}(F)=L_k(F)$ and $C_k^{\operatorname{reg}(G)}(G)=L_k(G)$, the canonical 
graded isomorphism $\Theta_{E,T}:C_k^T(E)\to L_k(E_T)$ of Theorem~\ref{cohnleavitt} satisfies 
$\Theta_{E,T}\circ\eta^*=\Phi_\eta^*$. Hence, $(L_k(E_T),\Phi_\eta^*)$ is a coequalizer of $\alpha^*$ and $\beta^*$ in 
the category of $\mathbb{Z}$-graded k-algebras and graded homomorphisms.
\end{proof}

Next, we exemplify Corollaries~\ref{admgrequal} and~\ref{leavittcoequalizer}.
\begin{example}\label{32}
Consider the following admissible graph homomorphisms $\alpha,\beta:F\to G$, together with their equalizer
constructed as in Corollary~\ref{admgrequal}.
\[
\begin{tikzcd}[column sep=large, ampersand replacement=\&]
\begin{tikzpicture}[
  baseline=(v.center),
  vertex/.style={circle,fill=black,minimum size=6pt,inner sep=0pt}
]
  \node[vertex,label=below:$v$] (v) at (0,0) {};
  \node[vertex,label=below:$v_g$] (vg) at (2,0) {};
  \node[vertex,label=below:$v'$] (vp) at (0,-1.5) {};
  \draw[->] (v) -- node[above] {$g$} (vg);
\end{tikzpicture}
\arrow[r,"\Phi_\eta"]
\&
\begin{tikzpicture}[
  baseline=(v.center),
  vertex/.style={circle,fill=black,minimum size=6pt,inner sep=0pt}
]
  \node[vertex,label=left:$v$] (v) at (0,0) {};
  \node[vertex,label=right:$v_f$] (vf) at (2,1.5) {};
  \node[vertex,label=right:$v_g$] (vg) at (2,0.5) {};
  \node[vertex,label=right:$v_1$] (v1) at (2,-0.5) {};
  \node[vertex,label=right:$v_2$] (v2) at (2,-1.5) {};
  \node at (2,-2.2) {$\vdots$};
  \draw[->] (v) -- node[above] {$f$} (vf);
  \draw[->] (v) -- node[above] {$g$} (vg);
  \draw[->] (v) -- node[below] {$e_1$} (v1);
  \draw[->] (v) -- node[below] {$e_2$} (v2);
\end{tikzpicture}
\arrow[r,shift left=1ex,"\alpha"]
\arrow[r,shift right=1ex,"\beta"']
\&
\begin{tikzpicture}[
  baseline=(w.center),
  vertex/.style={circle,fill=black,minimum size=6pt,inner sep=0pt}
]
  \node[vertex,label=left:$w$] (w) at (0,0) {};
  \node[vertex,label=right:$w_h$] (wh) at (2,0.5) {};
  \node[vertex,label=right:$w_1$] (w1) at (2,-0.5) {};
  \node[vertex,label=right:$w_2$] (w2) at (2,-1.5) {};
  \node at (2,-2.2) {$\vdots$};
  \draw[->] (w) -- node[above] {$h$} (wh);
  \draw[->] (w) -- node[below] {$x_1$} (w1);
  \draw[->] (w) -- node[below] {$x_2$} (w2);
\end{tikzpicture}
\end{tikzcd}
\]

The homomorphisms $\alpha$ and $\beta$ are defined by the formulas
\[
\alpha^0(v)=\beta^0(v)=w,\qquad
\alpha^0(v_g)=\beta^0(v_g)=w_h,\qquad
\alpha^1(g)=\beta^1(g)=h,
\]
\[
\alpha^0(v_f)=w_h,\qquad
\beta^0(v_f)=w_1,\qquad
\alpha^1(f)=h,\qquad
\beta^1(f)=x_1,
\]
and, for every $i\geq 1$,
\[
\alpha^0(v_i)=w_i,\qquad
\beta^0(v_i)=w_{i+1},\qquad
\alpha^1(e_i)=x_i,\qquad
\beta^1(e_i)=x_{i+1}.
\]
Both homomorphisms are proper and target-bijective. They are also regular, since neither $F$ nor $G$ has any regular 
vertices. The equalizer in the category of graphs and graph homomorphisms is the subgraph $E$ given by
\[
E^0=\{v,v_g\},\qquad E^1=\{g\}.
\]
Its inclusion into $F$ is admissible. However, it is not an equalizer in the admissible category of graphs.
Indeed, the homomorphism from a graph consisting of a single vertex to $F$ that sends this vertex
to $v$ is admissible and equalizes $\alpha$ and $\beta$. However, its factorization through $E$ cannot be regular, 
since it sends a sink to the regular vertex $v$ in $E$.

Let us apply the construction from Theorem~\ref{equalizer}. In this example,
$A=E^0=\{v,v_g\}$ is invariant, so the relative equalizer is $((E,T),\eta)$, where $\eta$ is the inclusion into $F$ and
\[
T=E^0\cap\operatorname{reg}(F)=\varnothing.
\]
By Corollary~\ref{admgrequal}, the pair $(E_T,\Phi_\eta)$ is an equalizer in the admissible category of graphs.
Since $B_E=\{v\}$, the construction of $E_T$ adds the vertex $v'$. It adds no edges, since no edge of $E$ ends
at $v$. Thus
\[
E_T^0=\{v,v_g,v'\},\qquad E_T^1=\{g\},
\]
and the equalizer homomorphism is defined by
\[
\Phi_\eta^0(v)=\Phi_\eta^0(v')=v,\qquad \Phi_\eta^0(v_g)=v_g,\qquad \Phi_\eta^1(g)=g.
\]
By Corollary~\ref{leavittcoequalizer}, the coequalizer algebra $L_k(F)/I$
is isomorphic to $L_k(E_T)$. The equalizer graph is the disjoint union of the single-edge graph
$v\xrightarrow{g}v_g$ and the isolated vertex $v'$. Hence
\[
L_k(F)/I\cong L_k(E_T)\cong M_2(k)\oplus k.
\]
\end{example}

For $k=\mathbb C$, the ideal defining the algebraic coequalizer is invariant under the involution because
$\alpha^*$ and $\beta^*$ are $*$-homomorphisms. Hence, the quotient algebra together with the quotient map is
also a coequalizer in the category of complex $*$-algebras. For two $*$-homomorphisms $\alpha^*,\beta^*:A\to B$, their
coequalizer in the category of $C^*$-algebras is the pair $(B/J,q)$, where $J$ is the closure of the ideal
given by~\eqref{coequalideal} and $q:B\to B/J$ is the canonical quotient map~(see, e.g.~\cite[Lemma~2.5]{KT}). 
The universal property of the enveloping $C^*$-algebra (see, e.g.~\cite[\S~10.1.11]{Palmer}) makes the $C^*$-envelope
functor left adjoint to the inclusion of $C^*$-algebras into the category of complex $*$-algebras admitting
an enveloping $C^*$-algebra. Hence this functor preserves coequalizers. The resulting $C^*$-algebra quotient map is
equivariant, and its surjectivity ensures that the factorization of any equivariant $*$-homomorphism
through it is equivariant. We arrive at

\begin{corollary}\label{cstarcoequal}
The functors defined in Corollaries~\ref{25} and~\ref{cstarfunct} transform equalizers in the admissible categories of 
relative graphs and graphs, respectively, into coequalizers in the category of $C^*$-algebras equipped with 
$\mathbb{T}$-actions and $\mathbb{T}$-equivariant $*$-homomorphisms.
\end{corollary}

\subsection{Quotients of graph algebras as coequalizers}

We now apply our coequalizer results to quotients of graph algebras. Let $F$ be a graph and let $X$ be a subgraph of
$F$. We write $F\cup_X F$ for the graph obtained by gluing two copies of $F$ along their common subgraph $X$, i.e.
a pushout graph of the two inclusions $X\hookrightarrow F$~\cite[Definition~3.7]{HT} (cf.~\cite[\S~3]{GQT}).
This construction allows us to establish a converse to the observation made in the proof of Theorem~\ref{31}
that the ideals defining coequalizers of homomorphisms induced by admissible graph homomorphisms are generated
by vertices.

\begin{corollary}\label{vertexcoequal}
Let $F$ be a graph and let $k$ be a field. The quotient of $L_k(F)$ by a two-sided ideal $I$ is a coequalizer of two 
homomorphisms induced by admissible graph homomorphisms if and only if $I$ is generated by vertex idempotents. The 
analogous statement holds for graph $C^*$-algebras, with ideals generated by vertex projections.
\end{corollary}

\begin{proof}
The necessity follows from the uniqueness of the coequalizer and the proofs of Theorem~\ref{31} and 
Corollary~\ref{leavittcoequalizer}. Conversely, suppose that $I$ is generated by vertex idempotents. As in the proof 
of Theorem~\ref{31}, set $X^0:=\{v\in F^0:v\notin I\}$. It follows from the discussion in Section~\ref{idealquot} that 
$X^0$ is invariant. Let $X$ be the associated subgraph of $F$ and let $\eta:X\hookrightarrow F$ be the natural
inclusion, which is admissible by~\cite[Proposition~3.4]{HT}. Consider the pushout graph $G:=F\cup_X F$ together with 
the canonical inclusions $\iota_1,\iota_2:F\to G$, which are admissible by~\cite[Lemma~3.8]{HT}.

By the construction of the pushout graph, the homomorphisms $\iota_1$ and $\iota_2$ agree precisely on the vertices and
edges of $X$. Since $X^0$ is invariant, the set $A$ in the proof of Theorem~\ref{equalizer} is precisely $X^0$.
Hence, viewing $\iota_1$ and $\iota_2$ as admissible relative graph homomorphisms, we know that their relative 
equalizer constructed in Theorem~\ref{equalizer} is $((X,T),\eta)$, where $T:=X^0\cap\operatorname{reg}(F)$. Hence, by 
the proof of Theorem~\ref{31}, the ideal defining the coequalizer of $\iota_1^*$ and $\iota_2^*$ is
\[
\langle v:v\in F^0\setminus X^0\rangle=I.
\]
The same argument applies to graph $C^*$-algebras.
\end{proof}

We next apply the construction from the proof of Corollary~\ref{vertexcoequal} to the canonical quotients
of relative graph $C^*$-algebras. Let $E$ be a graph and let $R\subseteq S\subseteq {\rm reg}(E)$. Since $R\subseteq S$,
the generators of $C^*(E,S)$ satisfy all the defining relations of $C^*(E,R)$. The universal property therefore
gives a surjection $C^*(E,R)\to C^*(E,S)$ sending each generator to its counterpart 
(see~\cite[Definitions~3.4 and 3.5]{MT}). This quotient imposes the Cuntz--Krieger relation at
each $v\in S\setminus R$. For a coequalizer formulation of this construction in the setting of relative
Cuntz--Pimsner algebras, see~\cite[\S~7]{Frei}. Next, we show that the same relations can be imposed by requiring two 
$*$-homomorphisms induced by admissible graph inclusions to agree in the quotient. To this end, we consider the 
associated graphs $E_R$ and $E_S$. First, we note that $E_S$ is an admissible subgraph of $E_R$.

\begin{lemma}\label{SRincl}
Let $E$ be a graph and let $R\subseteq S\subseteq {\rm reg}(E)$. The inclusion $\iota:E_S\hookrightarrow E_R$ is an
admissible graph homomorphism.
\end{lemma}

\begin{proof}
Since $\iota$ is injective, it is proper. The edges of $E_R$ that do not belong to $E_S$ are precisely the primed
edges whose ranges are the primed vertices indexed by $S\setminus R$. Thus every edge of $E_R$ ending at a
vertex of $E_S$ belongs to $E_S$, so $\iota$ is target bijective. Furthermore, by the construction of the
graphs $E_R$ and $E_S$, we have the equalities
\[
\operatorname{reg}(E_R)=\operatorname{reg}(E_S)
=\operatorname{reg}(E).
\]
In particular, $\iota$ is regular.
\end{proof}

Now, we consider the pushout graph $E_R\cup_{E_S}E_R$.

\begin{lemma}\label{SRequal}
Let $\iota_1,\iota_2:E_R\to E_R\cup_{E_S}E_R$ be the canonical inclusions of $E_R$ in the pushout
and let $\iota:E_S\to E_R$ be the natural inclusion. Then $(E_S,\iota)$ is an equalizer of $\iota_1$ and
$\iota_2$ in the admissible category of graphs.
\end{lemma}

\begin{proof}
By Lemma~\ref{SRincl}, $\iota$ is admissible. Hence $\iota_1$ and $\iota_2$ are admissible
by~\cite[Lemma~3.8]{HT}. By construction, they agree precisely on the vertices and edges of $E_S$, so
$(E_S,\iota)$ is their equalizer in the category of graphs and graph homomorphisms.

As observed in the proof of Lemma~\ref{SRincl}, every regular vertex of $E_S$ is also regular in $E_R$.
Thus there are no breaking vertices of $E_R$ relative to $E_S$. The assertion now follows from 
Corollary~\ref{equalnobreak}.
\end{proof}

Theorem~\ref{cohnleavitt} gives the $*$-isomorphism $L_{\mathbb C}(E_S)\cong C_{\mathbb C}^S(E)$
between the dense $*$-subalgebras. By the universal property of the enveloping 
$C^*$-algebras~\cite[Theorem~10.1.11]{Palmer}, this isomorphism extends uniquely to a 
$*$-isomorphism $C^*(E_S)\cong C^*(E,S)$.

\begin{proposition}
Let $E$ be a graph and consider the subsets $R\subseteq S\subseteq {\rm reg}(E)$. Furthermore, let
$\iota_1,\iota_2:E_R\to E_R\cup_{E_S}E_R$ be the canonical inclusions of $E_R$ in the pushout.
Then $C^*(E,S)$ together with the canonical quotient $C^*(E,R)\longrightarrow C^*(E,S)$ is the coequalizer of
$\iota_1^*$ and $\iota_2^*$ in the category of $C^*$-algebras equipped with $\mathbb{T}$-actions and 
$\mathbb{T}$-equivariant $*$-homomorphisms.
\end{proposition}

\begin{proof}
By Lemma~\ref{SRequal}, the pair $(E_S,\iota)$, where $\iota:E_S\to E_R$ is the natural inclusion, is an
equalizer of $\iota_1$ and $\iota_2$ in the admissible category of graphs. Hence, the pair
$(C^*(E_S),\iota^*)$ is a coequalizer of $\iota_1^*$ and $\iota_2^*$ by Corollary~\ref{cstarcoequal}.

To identify this pair with $(C^*(E,S),q)$, where $q$ is the canonical quotient, we use the formulas for
$\Theta_{E,R}$ and $\Theta_{E,S}$ in~\eqref{Theta1} and~\eqref{Theta2}. The map $\iota^*$ sends the generators
indexed by vertices and edges of $E_S$ to their counterparts and the remaining generators to zero.
In particular, it removes exactly those primed summands that occur in the formulas for $\Theta_{E,R}$ but not
in those for $\Theta_{E,S}$. Therefore, under the canonical isomorphisms, $\iota^*$ sends each generator
of $C^*(E,R)$ to the corresponding generator of $C^*(E,S)$, which identifies it with $q$.
\end{proof}
\begin{remark}
For $v\in S\setminus R$, let $v''$ denote the copy of the primed sink $v'$ in the first copy of $E_R$ in
$E_R\cup_{E_S}E_R$. The sinks indexed by vertices in $S\setminus R$ lie outside $E_S$, so their two copies
remain distinct in $E_R\cup_{E_S}E_R$. Under the canonical isomorphism $C^*(E_R)\cong C^*(E,R)$, we have
\[
\iota_1^*(P_{v''})-\iota_2^*(P_{v''})
=
P_v-\sum_{s_E(e)=v}S_eS_e^*.
\]
Thus the Cuntz--Krieger relation at $v$ is imposed by requiring the two induced homomorphisms to agree on the
projection at $v''$.  
\end{remark}

\begin{remark}
The above construction also yields the canonical quotient
$C_k^R(E)\to C_k^S(E)$ as a coequalizer of graded
homomorphisms induced by the inclusions
$\iota_1,\iota_2:E_R\to E_R\cup_{E_S}E_R$.
\end{remark}

We end the section with an example from noncommutative topology.

\begin{example}
Let $E$ be the graph with one vertex $v$ and one loop $a$. Take $R=\varnothing$ and $S=\{v\}$. The graphs $E_S$, $E_R$,
and $E_R\cup_{E_S}E_R$ are shown below.
\[
\begin{tikzcd}[column sep=large, ampersand replacement=\&]
\begin{tikzpicture}[
  baseline=(v.center),
  vertex/.style={circle,fill=black,minimum size=6pt,inner sep=0pt}
]
  \node[vertex,label=below:$v$] (v) at (0,0) {};
  \draw[->] (v.north west)
    .. controls (-0.85,0.85) and (0.85,0.85) ..
    node[midway,above] {$a$} (v.north east);
\end{tikzpicture}
\arrow[r,"\iota"]
\&
\begin{tikzpicture}[
  baseline=(v.center),
  vertex/.style={circle,fill=black,minimum size=6pt,inner sep=0pt}
]
  \node[vertex,label=below:$v$] (v) at (0,0) {};
  \node[vertex,label=below:$v'$] (vp) at (2,0) {};
  \draw[->] (v.north west)
    .. controls (-0.85,0.85) and (0.85,0.85) ..
    node[midway,above] {$a$} (v.north east);
  \draw[->] (v) -- node[above] {$a'$} (vp);
\end{tikzpicture}
\arrow[r,shift left=1ex,"\iota_1"]
\arrow[r,shift right=1ex,"\iota_2"']
\&
\begin{tikzpicture}[
  baseline=(v.center),
  vertex/.style={circle,fill=black,minimum size=6pt,inner sep=0pt}
]
  \node[vertex,label=below:$v$] (v) at (0,0) {};
  \node[vertex,label=right:$v'_1$] (vp1) at (2,0.75) {};
  \node[vertex,label=right:$v'_2$] (vp2) at (2,-0.75) {};
  \draw[->] (v.north west)
    .. controls (-0.85,0.85) and (0.85,0.85) ..
    node[midway,above] {$a$} (v.north east);
  \draw[->] (v) -- node[above] {$a'_1$} (vp1);
  \draw[->] (v) -- node[below] {$a'_2$} (vp2);
\end{tikzpicture}
\end{tikzcd}
\]
The graph $C^*$-algebra of $E_R$ is the Toeplitz algebra $\mathcal T$, and the graph $C^*$-algebra of
$E_R\cup_{E_S}E_R$ is the $C^*$-algebra of the generic Podleś sphere (see, e.g.,~\cite[\S 3]{HS}). The latter
algebra can also be realized as the pullback $\mathcal T\oplus_{C(\mathbb T)}\mathcal T$, where both
maps to $C(\mathbb T)$ are the Toeplitz symbol map $\sigma$~\cite[Proposition~1.2]{Sheu91}.
Furthermore,~\cite[Theorem~3.1]{HRT} identifies $C^*(E_R\cup_{E_S}E_R)$ with
$\mathcal T\oplus_{C(\mathbb T)}\mathcal T$ in such a way that $\iota_1^*$ and $\iota_2^*$ are its coordinate
projections. The preceding proposition then shows that $(C(\mathbb T),\sigma)$ is the coequalizer of the two
coordinate projections.

The coequalizer property of the symbol map also follows directly from the above pullback presentation and the
surjectivity of $\sigma$. Our construction shows how both the pullback and the coequalizer arise from the
same diagram of directed graphs. Just as the equalizer of the two hemisphere inclusions recovers the equator
of the classical sphere, the coequalizer of the two restrictions from the Podleś sphere to its quantum
discs recovers the symbol map, which is a noncommutative analogue of restriction to the boundary.
\end{example}

\bibliographystyle{plain}
\bibliography{join}

\end{document}